\documentclass[pdflatex,sn-mathphys-num]{sn-jnl}
\usepackage{graphicx}%
\usepackage{multirow}%
\usepackage{amsmath,amssymb,amsfonts}%
\usepackage{amsthm}%
\usepackage{mathrsfs}%
\usepackage[title]{appendix}%
\usepackage{xcolor}%
\usepackage{textcomp}%
\usepackage{manyfoot}%
\usepackage{booktabs}%
\usepackage{algorithm}%
\usepackage{algorithmicx}%
\usepackage{algpseudocode}%
\usepackage{listings}%

\begin{document}

\title[Mimetic Differences for Maxwell Equations]{High-Order Mimetic Difference Schemes For Maxwell Equations}


\author*[1]{\fnm{Miguel A} \sur{Dumett}}\email{mdumett@sdsu.edu}

\author[1,2]{\fnm{Jose E} \sur{Castillo}}\email{jcastillo@sdsu.edu}

\affil*[1]{\orgdiv{Computational Science Research Center}, \orgname{San Diego State University}, \orgaddress{\street{5500 Campanile Drive}, \city{San Diego}, \postcode{92182}, \state{California}, \country{USA}}}

\affil[2]{\orgdiv{Department of Mathematics}, \orgname{San Diego State University}, \orgaddress{\street{5500 Campanile Drive}, \city{City}, \postcode{92182}, \state{California}, \country{USA}}}


\abstract{In this paper we present a solution to Maxwell equations with periodic boundary conditions using mimetic differences. The equations are written in the Hamiltonian canonical formulation. Mimetic differences are used to write high-order discrete analogs of the curl operator that is part of the Maxwell equations formulation. The curl operator is based on a divergence formulation; its input and output data are at the cell centers. This is to avoid interpolations when move around data from faces to centers. Splitting geometrical methods of high-order are used for time discretization. Numerical results show the improvement of accuracy when passing from accuracy order two to four, six and eight.}




\maketitle

\section{Introduction}
In oil and gas exploration principles and models are used not only from continuum and fluid mechanics but also from electromagnetism. Maxwell's equations form the fundamental physical basis for electrical and electromagnetic fields. In particular, Controlled-Source Electromagnetics, or sea bed logging, is mostly offshore geophysical technique, and uses different techniques to investigate the geological subsurface typically using low frequency electromagnetic signals generated by artificial controllable source systems operated in a marine setting. Various subsurface strata are made up of materials with different electromagnetic properties in terms of their resistivity and/or conductivity and chargeability. Resistivity differences among different materials are used to map geological formations in the subsurface. A controlled source sends a time-varying electromagnetic field into the surface that propagates through sediment formations in all directions and it is conducted differently by the resistivities of pore fluids and rocks it encounters that causes attenuation of the field the further it travels from the source. The fact that hydrocarbons exhibit different resistivities determine with high probability whether or not hydrocarbon bearing formations are present in the subsurface. These can be used to obtain several characteristics of the gas and oil reservoirs, in particular these last two elements are more resisitive. Rock boundary formations can be determined by solving an inverse problem on the resistivity parameters. Assuming initial values for those one introduces an initial electromagnetic field at known locations and following Maxwell wave equations one can predict and measure fields at electromagnetic receiver locations. By computing the error functional, and in case these are large, one can use the adjoint equation for computing the partial derivatives with respect to the resistivities to modify their previous value and with those modified values repeat the process until errors below tolerance are achieved \cite{eide}.

Yee \cite{yee} proposed a numerical scheme for solving time-dependent Maxwell's equations on rectangular meshes using a staggered discretization with edge unknowns for the electric field and face unknowns for the magnetic field. Yee proposed a leapfrog scheme for marching in time so that the $\vec E$-field updates are conducted midway during each time-step between successive $\vec B$-field updates, and conversely. Yee's work \cite{yee} is considered the foundation of several numerical schemes for computational electromagnetics, among them the finite difference time domain (FDTD) method \cite{taflove}. Among the drawbacks of this method is the high memory and runtime cost, numerical dispersion that creates numerical artifacts over long durations, and that dispersive properties require additional effort compared to frequency-domain methods.

The purpose of this investigation is to numerically solve with high-order of accuracy the three-dimensional (3D) Maxwell equation for periodic boundary conditions with high-order accuracy using mimetic differences. 

The four equations in the absence  of charges and currents reduce to Gauss and Faraday laws
\begin{equation}
\frac{\partial \vec E}{\partial t} = \frac{1}{\epsilon_0} \, \nabla \times \vec B, \qquad \frac{\partial \vec B}{\partial t} = - \frac{1}{\mu_0} \, \nabla \times \vec E, \label{eq0}
\end{equation}
where one assumes that $\nabla \cdot \vec E = 0 = \nabla \cdot \vec B$. 

The presence of the curl operator demands a mimetic difference discrete analog of the 3D curl. In Section 2, the approach followed for the construction of the curl mimetic operator is discussed. The goal to approximate Maxwell's evolution equations with a high-order accurate scheme imposes to use also a high-order time discretization scheme. In Section 3, it is exhibited how such a high-order mimetic difference scheme is built leveraging on geometric integrators for Hamiltonian systems. In Section 4, numerical evidence of the high-order accuracy of the mimetic difference scheme is shown. A principal characteristic of the scheme is that it only requires a small number of cells to display a uniform high degree of accuracy over the whole domain. Section 5 draws some conclusions of this work.

\section{The 3D curl mimetic difference operator}
Before introducing the mimetic difference curl operator for periodic boundary conditions we give a summary of mimetic differences.

\subsection{Mimetic differences}
Mimetic methods \cite{gerritsma, veiga, shashkov, arnold} are numerical methods for solving partial differential equations (PDEs) that are used to construct numerical schemes that preserve certain structures, symmetries, identities, etc., in addition to achieving an accurate numerical solution. Mimetic differences (MD) is a mimetic method that are characterized uniquely among other mimetic methods by several properties such uniform accuracy, simplicity to use and implement, compact versions of the differential operators, and that high-order accuracy at each grid point is achieved by using a stencil of neighbors (the higher the accuracy the larger the stencil). MD was introduced in \cite{grone} for one-dimensional (1D) domains and later extended to two-dimensions (2D) and 3D in \cite{kronecker}. Later a more efficient version with similar properties was presented in \cite{corbino}. This second version is implemented in the Mimetic Operators Library Enhanced (MOLE) \cite{joss, R202307}. Recently, a more abstract and general formulation that allows to mathematically demonstrate the preservation of mass, energy, and momentum for systems of conservation laws with smooth data has been published in \cite{R202407}. Convergence of MD schemes for some other PDEs with specific time discretization schemes can be found for example in \cite{R202305}.

Although in 3D hexahedral meshes there exists four types of geometrical elements that can be used to store variables (cell centers, faces, edges, and nodes), MD methods work on a mesh only composed of hexahedrals with a couple of grids: one containing cell centers, and the other one comprising cell face centers (although MOLE contains some functionality defined on nodes). This constrain simplifies the number of differential operators for which a discrete analog has to be built, but also impose the necessity of introducing mimetic interpolation operators $I_D, I_G$ to move data from centers from/to faces \cite{R202202}. The original operators incorporated non-periodic boundary computations but now MOLE also offers special operators for operators defined on PDEs with periodic boundary conditions.

MD aims to replicate, in the discrete realm, vector calculus. The cell face centers or primal grid $X_F$ is used to define discrete vector fields, and the cell center grid or dual grid $X_C$ is used to define discrete scalar fields. The discrete analog of the divergence is represented by a sparse matrix $D:X_F \to X_C$ and the discrete analog of the gradient is represented by a sparse matrix $G:X_C \to X_F$. These two 1D discrete analogs satisfy exactly the fundamental theorem of calculus. Mimetic quadrature operators $Q, P$ were introduced in \cite{grone} to approximate accurately the integration by parts (IBP) 1D formula. Their extensions to 2D and 3D approximate accurately the Green-Gauss-Stokes formula (also called the extended version of the Gauss divergence theorem, or the formula derived using Green identities from the Gauss divergence formula) using extensions to 2D and 3D of the interpolations when required \cite{R202301, anand}. The approximation of these integral formulas triggers discrete vector calculus identities in the integral form \cite{R202301}.

MD methods have been used to solve a variety of PDEs in applications in different research areas such as medicine, fluid mechanics, geophysics, image processing, differential geometry, wave propagation, etc.

\subsection{The 3D curl operator}
Although the curl operates on vector fields and produces vector fields, in the context of a finite domain it deals with the boundary, for both input and output, in different possible ways. These considerations are aggravated when trying to define a discrete analog of a curl operator in both 2D and 3D. Several versions of MD curls can be found on \cite{runyan, R201404, miranda}. A history of them, as well as several considerations on how to construct different 2D and 3D curls are provided in \cite{R202615}. In the latter reference, it is derived the following 3D curl discrete analog that has as input and output cell centers, based on the divergence operator, and which is the basis to generate the 3D curl for periodic boundary conditions that is used in this work:
\begin{eqnarray*}
C_g^{(k)} = \left( \begin{array}{ccc}
& - D_z^{(k)} (I_D)_z^{(k)} \otimes {\tilde I}_n \otimes {\tilde I}_m & {\tilde I}_o \otimes D_y^{(k)} (I_D)_y^{(k)} \otimes {\tilde I}_m \\
D_z^{(k)} (I_D)_z^{(k)} \otimes {\tilde I}_n \otimes {\tilde I}_m & & - {\tilde I}_o \otimes {\tilde I}_n \otimes D_x^{(k)} (I_D)_x^{(k)} \\
- {\tilde I}_o \otimes D_y^{(k)} (I_D)_y^{(k)} \otimes {\tilde I}_m & {\tilde I}_o \otimes {\tilde I}_n \otimes D_x^{(k)} (I_D)_x^{(k)} & 
\end{array} \right),
\end{eqnarray*}
where $(I_D)_p^{(k)}$ is the 1D interpolation operator from cell centers to cell faces of order $k$ along the $p$-axis, and ${\hat I}_q$ is the $(q+2) \times q$ matrix, with first and last zero rows, and the $q \times q$ identity matrix in the middle, or
\[
{\hat I}_q = \left( \begin{array}{ccc} 
0 & \cdots & 0 \\
& I_q & \\
0 & \cdots & 0
\end{array} \right),
\qquad 
\text{and}
\qquad
{\tilde I}_q = {\hat I}_q {\hat I}_q^T = \left( \begin{array}{ccc} 
0 & \cdots & 0 \\
\vdots & I_q & \vdots \\
0 & \cdots & 0
\end{array} \right),
\] 
is the identity matrix of order $q \times q$ surrounded by one layer of zeros.

\section{The mimetic difference scheme}
Maxwell equations (\ref{eq0}) are evolution equations. Aiming to use a high-order MD scheme for the spatial curl it is required to avoid losing accuracy a high-order time derivative discretization scheme. High-order time discretization are difficult to find but for Hamiltonian systems high-order geometrical methods are available.

Instead of formulating Maxwell equations (\ref{eq0}) with the Hamiltonian
\[
H_0(\vec E,\vec B) = \int_\Omega \left( \frac{\epsilon_0}{2} \, \| \vec E {\|}^2 + \frac{1}{2 \mu_0} \, \| \vec B {\|}^2 \right) \; d^3 r,
\]
it is convenient to use the canonical formulation
\begin{equation}
H(\vec A,\vec \Pi) = \int_\Omega \left( \frac{1}{2 \epsilon_0} \, \| \vec \Pi {\|}^2 + \frac{1}{2 \mu_0} \, \| \nabla \times \vec A {\|}^2 \right) \; d^3 r, \label{eqH}
\end{equation}
where $\vec A$ is a vector potential and $\vec \Pi$ is the conjugate momentum.

Then, instead of using Maxwell equations (\ref{eq0}) we use
\begin{equation}
\dot{\vec A} = \frac{1}{\epsilon_0} \vec \Pi, \qquad \dot{\vec \Pi} = - \frac{1}{\mu_0} \, \nabla \times (\nabla \times \vec A), \label{eqODE}
\end{equation}
where
\begin{eqnarray*}
\dot{\vec A} & = & \frac{\delta H}{\delta{\vec \Pi}} = \frac{1}{\epsilon_0} \vec \Pi = - \vec E, \\
\dot{\vec \Pi} & = & = - \frac{\delta H}{\delta \vec A} = - \frac{1}{\mu_0} \, \nabla \times (\nabla \times \vec A) = - \frac{1}{\mu_0} \, \nabla \times \vec B. 
\end{eqnarray*}
If $\mathcal A, \mathcal R$ are the discrete versions of the vector fields $\vec A, \vec \Pi$, respectively, defined on the centers
\begin{equation}
\frac{d \mathcal A}{dt} =  \frac{1}{\epsilon_0} \mathcal R, \qquad \frac{d \mathcal R}{dt} = - \frac{1}{\mu_0} \, {C^{(k)}}^2 \mathcal A, \label{eqms}
\end{equation}
where $C^{(k)}$ is the $k$-th order MD discrete analog of the 3D curl $C_g$. Since $C$ is not implemented in MOLE, its construction follows the formula for $C_g$ using MOLE operators $D, I_D$ for periodic boundary conditions.

Once $\vec A, \vec \Pi$ have been obtained, one can recover $\vec E, \vec B$ by $\vec E = - \frac{1}{\epsilon_0} \, \Pi, \vec B = \nabla \times \vec A$, respectively.

For the discretization of the time derivatives one can use Composition methods of orders $k = 2,4,6,8$ \cite{hairer, verwer, vandekerckhove, anandcomp}. However, because of the additive form of the Hamiltonian one can use geometrical splitting methods of the same orders \cite{hairer}. Each stage of this family of algorithms is explicit.

%

\section{Numerical results}

\begin{figure}[h!]   
\vspace{-0.5cm}
  \centering
  \begin{minipage}{0.48\textwidth}
    \centering
    \includegraphics[width=\linewidth]{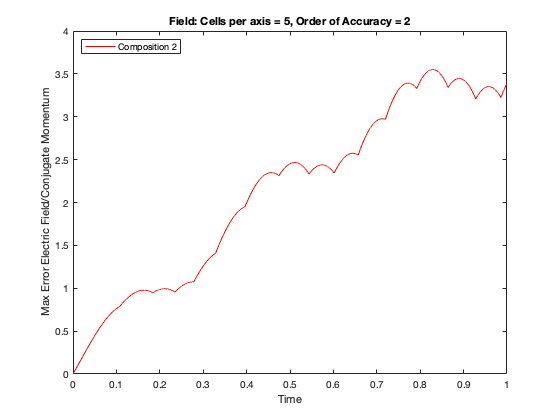}
    \vspace{0cm}
    \caption{$\vec E$ maximum error for order of accuracy $k=2$ and $m=n=o=5$.}
    \label{fig:max20k2}
  \end{minipage}\hfill
  \begin{minipage}{0.48\textwidth}
    \centering
    \includegraphics[width=\linewidth]{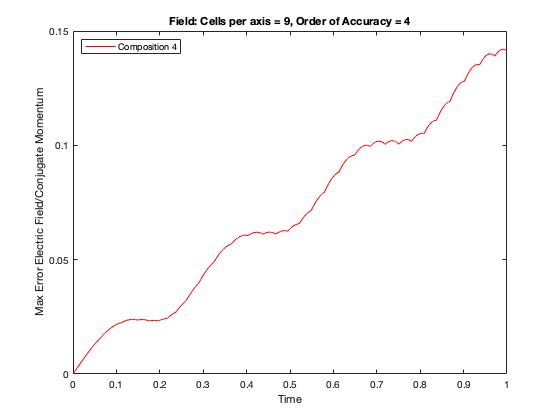}
    \vspace{0cm}
    \caption{$\vec E$ maximum error for order of accuracy $k=4$ and $m=n=o=9$.}
    \label{fig:max20k4}
  \end{minipage}
\end{figure}
\begin{figure}[h!]   
\vspace{-0.5cm}
  \begin{minipage}{0.48\textwidth}
    \centering
    \includegraphics[width=\linewidth]{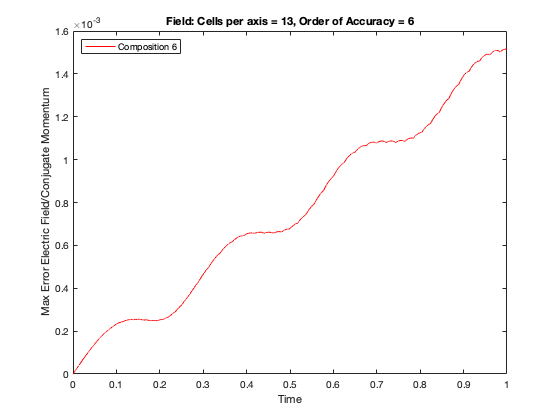}
    \vspace{0cm}
    \caption{$\vec E$ maximum error for order of accuracy $k=6$ and $m=n=o=13$.}
    \label{fig:max20k6}
  \end{minipage}\hfill
  \begin{minipage}{0.48\textwidth}
    \centering
    \includegraphics[width=\linewidth]{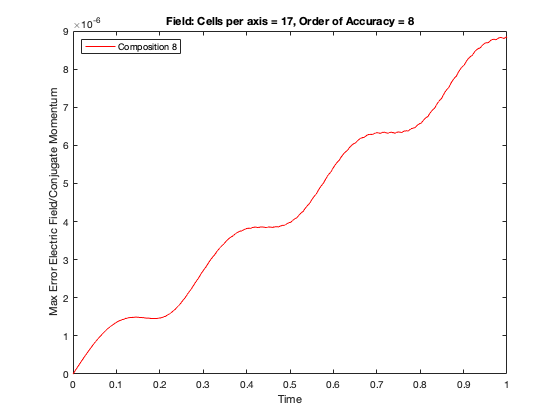}
    \vspace{0cm}
    \caption{$\vec E$ maximum error for order of accuracy $k=8$ and $m=n=o=17$.}
    \label{fig:max20k8}
  \end{minipage}
\end{figure}

The maximum error plots of the electric fields for accuracy orders $k = 2,4,6,8$, with $m, n, o$ the number of elements in directions $x,y,z$, respectively, set all three to $2k+1$ (the minimum number of cells needed for $k$), are drawn in Figures \ref{fig:max20k2}, \ref{fig:max20k4}, \ref{fig:max20k6}, and \ref{fig:max20k8}, respectively. These plots demonstrate that increasing the degree of accuracy (and implicitly the number of cells in each direction) reduces the maximum error between the approximate and exact electric fields to the order of $10^{-6}$ with just $17$ cells in each direction.

\begin{figure}[h!]   
  \centering
  \begin{minipage}{0.48\textwidth}
    \centering
    \includegraphics[width=\linewidth]{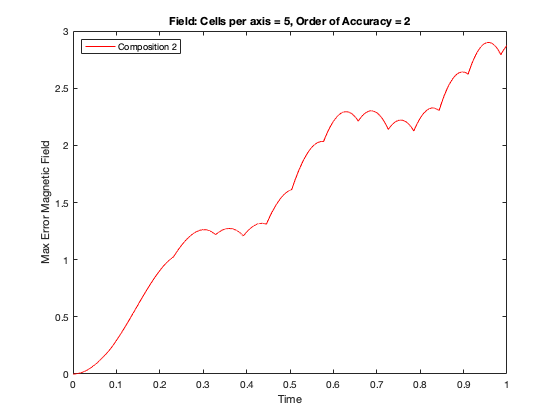}
    \vspace{0cm}
    \caption{$\vec B$ maximum error for order of accuracy $k=2$ and $m=n=o=5$.}
    \label{fig:max25k2}
  \end{minipage}\hfill
  \begin{minipage}{0.48\textwidth}
    \centering
    \includegraphics[width=\linewidth]{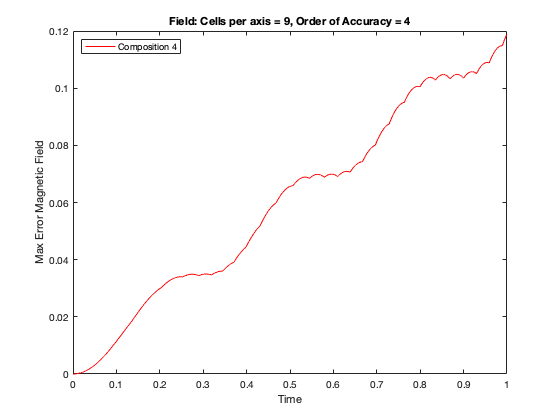}
    \vspace{0cm}
    \caption{$\vec B$ maximum error for order of accuracy $k=4$ and $m=n=o=9$.}
    \label{fig:max25k4}
  \end{minipage}
\end{figure}
\begin{figure}[h!]   
  \begin{minipage}{0.48\textwidth}
    \centering
    \includegraphics[width=\linewidth]{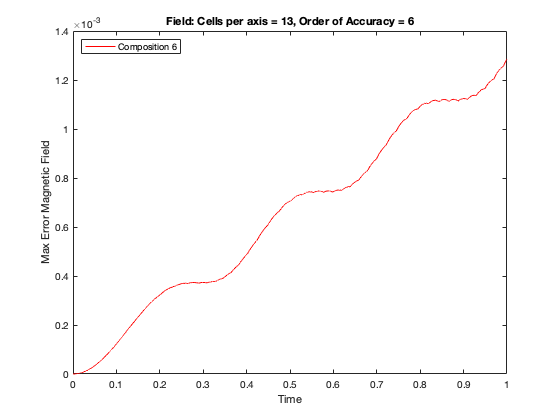}
    \vspace{0cm}
    \caption{$\vec B$ maximum error for order of accuracy $k=6$ and $m=n=o=13$.}
    \label{fig:max25k6}
  \end{minipage}\hfill
  \begin{minipage}{0.48\textwidth}
    \centering
    \includegraphics[width=\linewidth]{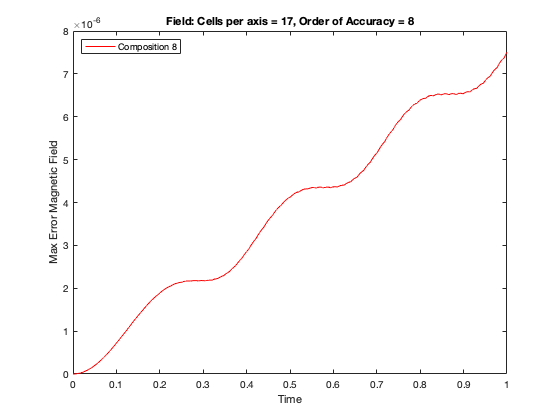}
    \vspace{0cm}
    \caption{$\vec B$ maximum error for order of accuracy $k=8$ and $m=n=o=17$.}
    \label{fig:max25k8}
  \end{minipage}
\end{figure}

The following test problem has been taken from \cite{fornberg}. The domain is $[0,1]^3$. In addition, $\epsilon_0 = \mu_0 = 1$. The exact solution is $\vec E = (E_x,E_y,E_z), \vec H = (H_x,H_y,H_z)$ given by
\begin{align*}
E_x &= \cos(2 \pi (x+y+z) - 2 \sqrt{3} \pi t), & H_x &= \sqrt{3} \, E_x, \nonumber \\
E_y &= -2 \, E_x, & H_y &= 0, \label{mess3d} \\
E_z &= E_x, & H_z &= - \sqrt{3} \, E_x, \nonumber
\end{align*}
with periodic boundary conditions. The initial condition is obtained directly from the exact solution. 

This problem is transformed from the $\vec E, \vec B$ variables to the $\vec A, \vec \Pi$ variables. Boundary conditions stay the same, and the exact solution in the new variables is $\Pi = - \epsilon_0 \vec E$ and 
\[
\vec A = \frac{\sqrt{3}}{2 \pi} \sin(2 \pi (x+y+z) - 2 \pi \sqrt{3} t) (1,0,1).
\]

The maximum error plots of the magnetic fields for accuracy orders $k = 2,4,6,8$ with $2k+1$ cells in each direction are drawn in Figures \ref{fig:max25k2}, \ref{fig:max25k4}, \ref{fig:max25k6}, and \ref{fig:max25k8}, respectively. These plots show that increasing the degree of accuracy reduces the maximum error between the approximate and exact magnetic fields to the order of $10^{-6}$ with just $17$ cells in each direction.

\begin{figure}[h!]   
\vspace{-0.5cm}
  \centering
  \begin{minipage}{0.48\textwidth}
    \centering
    \includegraphics[width=\linewidth]{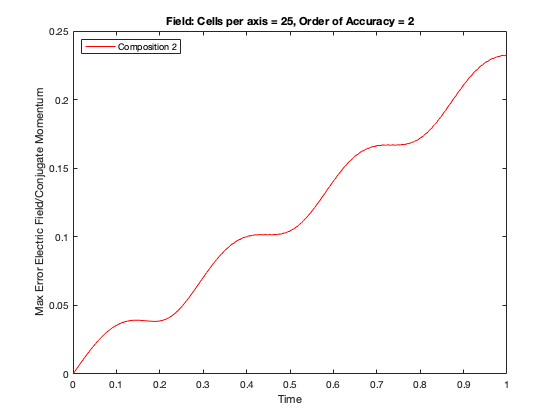}
    \vspace{0cm}
    \caption{$\vec E$ maximum error for order of accuracy $k=2$ and $m=n=o=25$.}
    \label{fig:max25k2E}
  \end{minipage}\hfill
  \begin{minipage}{0.48\textwidth}
    \centering
    \includegraphics[width=\linewidth]{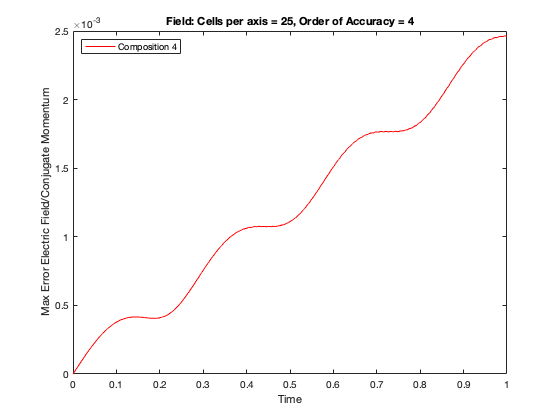}
    \vspace{0cm}
    \caption{$\vec E$ maximum error for order of accuracy $k=4$ and $m=n=o=25$.}
    \label{fig:max25k4E}
  \end{minipage}
\end{figure}
\begin{figure}[h!]   
\vspace{-0.5cm}
  \begin{minipage}{0.48\textwidth}
    \centering
    \includegraphics[width=\linewidth]{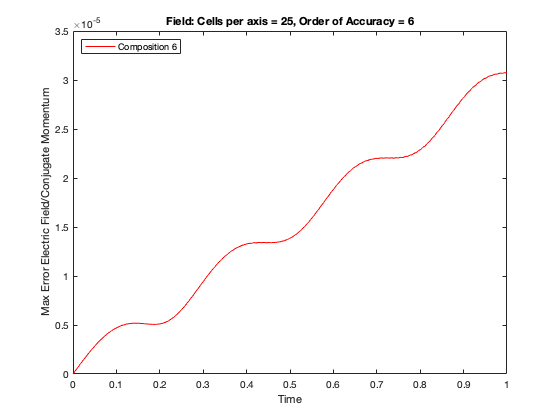}
    \vspace{0cm}
    \caption{$\vec E$ maximum error for order of accuracy $k=6$ and $m=n=o=25$.}
    \label{fig:max25k6E}
  \end{minipage}\hfill
  \begin{minipage}{0.48\textwidth}
    \centering
    \includegraphics[width=\linewidth]{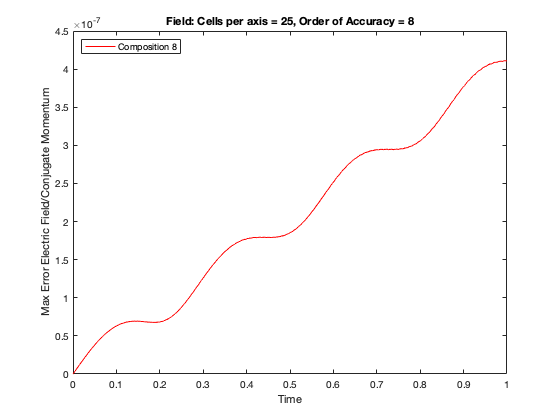}
    \vspace{0cm}
    \caption{$\vec E$ maximum error for order of accuracy $k=8$ and $m=n=o=25$.}
    \label{fig:max25k8E}
  \end{minipage}
\end{figure}

The maximum error plots of the electric fields for accuracy orders $k = 2,4,6,8$, with $m, n, o$ the number of elements in directions $x,y,z$, respectively, set all three to $25$ (the minimum number of cells needed for $k$), are drawn in Figures \ref{fig:max25k2E}, \ref{fig:max25k4E}, \ref{fig:max25k6E}, and \ref{fig:max25k8E}, respectively. These plots demonstrate that increasing the degree of accuracy (and implicitly the number of cells in each direction) reduces the maximum error between the approximate and exact electric fields to the order of $10^{-1}, 10^{-3}, 10^{-5}, 10^{-7}$, respectively, with just $25$ cells in each direction.

\begin{figure}[h!]   
  \centering
  \begin{minipage}{0.48\textwidth}
    \centering
    \includegraphics[width=\linewidth]{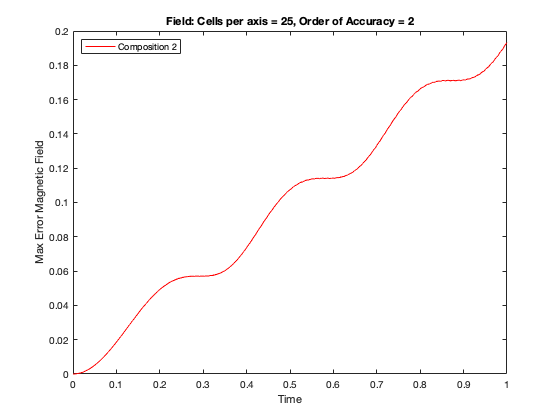}
    \vspace{0cm}
    \caption{$\vec B$ maximum error for order of accuracy $k=2$ and $m=n=o=25$.}
    \label{fig:max25k2B}
  \end{minipage}\hfill
  \begin{minipage}{0.48\textwidth}
    \centering
    \includegraphics[width=\linewidth]{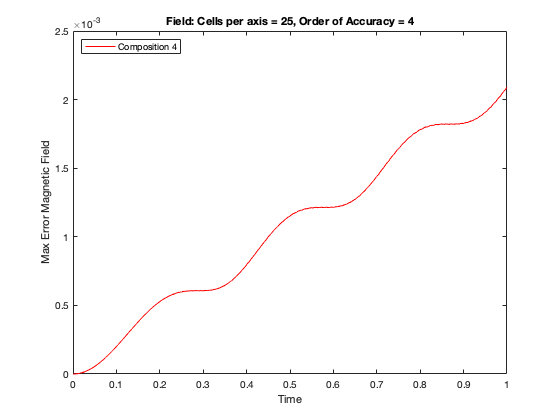}
    \vspace{0cm}
    \caption{$\vec B$ maximum error for order of accuracy $k=4$ and $m=n=o=25$.}
    \label{fig:max25k4B}
  \end{minipage}
\end{figure}
\begin{figure}[h!]   
  \begin{minipage}{0.48\textwidth}
    \centering
    \includegraphics[width=\linewidth]{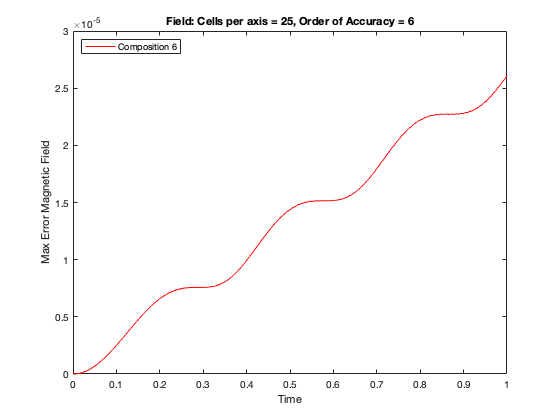}
    \vspace{0cm}
    \caption{$\vec B$ maximum error for order of accuracy $k=6$ and $m=n=o=25$.}
    \label{fig:max25k6B}
  \end{minipage}\hfill
  \begin{minipage}{0.48\textwidth}
    \centering
    \includegraphics[width=\linewidth]{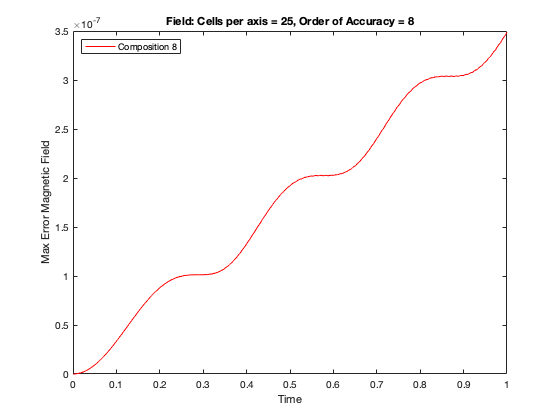}
    \vspace{0cm}
    \caption{$\vec B$ maximum error for order of accuracy $k=8$ and $m=n=o=25$.}
    \label{fig:max25k8B}
  \end{minipage}
\end{figure}

The maximum error plots of the magnetic fields for accuracy orders $k = 2,4,6,8$ with $25$ cells in each direction are drawn in Figures \ref{fig:max25k2B}, \ref{fig:max25k4B}, \ref{fig:max25k6B}, and \ref{fig:max25k8B}, respectively. These plots show that increasing the degree of accuracy reduces the maximum error between the approximate and exact magnetic fields to the order of $10^{-1}, 10^{-3}, 10^{-5}, 10^{-7}$, respectively, with just $25$ cells in each direction.

\section{Conclusions}
In this paper, it is demonstrated that using high-order mimetic differences schemes for solving Maxwell equations with periodic boundary conditions written in the Hamiltonian canonical formulation can be solved with small maximum error for a small number of cells in each direction. This simulation seems to exhibit that mimetic differences do not suffer from all the same drawbacks that FDTD does. 

\backmatter




\section*{Declarations}

\begin{itemize}
\item Funding: The authors are partially supported by the San Diego State University.
\item Conflict of interest/Competing interests (check journal-specific guidelines for which heading to use): No conflicts of interest exist.
\item Ethics approval and consent to participate: Not applicable.
\item Consent for publication: Not applicable.
\item Data availability: Not applicable.
\item Materials availability: Not applicable.
\item Code availability: The MATLAB code is available.
\item Author contribution: Miguel Dumett contributed with conceptualization, writing, software, review and editing. Jose Castillo contributed with conceptualization and editing.
\end{itemize}

%
%
%
%
%

\bibliography{sn-bibliography}

\end{document}